\documentclass[pdflatex,sn-mathphys-num]{sn-jnl}
\usepackage{amsmath,amssymb,amsthm,mathtools}
\usepackage{booktabs,array,enumitem}
\usepackage{xcolor}
\theoremstyle{thmstyleone}
\newtheorem{theorem}{Theorem}[section]
\newtheorem{lemma}[theorem]{Lemma}
\newtheorem{proposition}[theorem]{Proposition}
\newtheorem{corollary}[theorem]{Corollary}
\theoremstyle{thmstylethree}
\newtheorem{definition}[theorem]{Definition}
\theoremstyle{thmstyletwo}

\setlist{itemsep=2pt,topsep=4pt}
\hypersetup{hidelinks,bookmarksdepth=2,pdftitle={Simple uniform polytopes in every dimension},pdfauthor={Andrea Aveni}}
\newcommand{\R}{\mathbb R}
\newcommand{\Q}{\mathbb Q}
\newcommand{\Z}{\mathbb Z}
\newcommand{\conv}{\operatorname{conv}}
\newcommand{\cone}{\operatorname{cone}}
\newcommand{\Span}{\operatorname{span}}
\newcommand{\aff}{\operatorname{aff}}
\newcommand{\rk}{\operatorname{rk}}
\newcommand{\W}{\mathcal{W}}
\newcommand{\D}{\mathcal D}
\newcommand{\C}{\mathcal C}
\begin{document}
\title[Simple uniform polytopes]{Simple uniform polytopes in every dimension}
\author*[1]{\fnm{Andrea} \sur{Aveni}}\email{anav@math.ku.dk}
\affil*[1]{\orgdiv{Department of Mathematical Sciences},
\orgname{University of Copenhagen}, \orgaddress{\street{Universitetsparken 5},
\city{Copenhagen}, \postcode{2100}, \country{Denmark}}}
\abstract{We classify the finite uniform polytopes, convex and
nonconvex, whose abstract vertex figures are simplices; we call them
simple. We work with Euclidean vertex realizations in which every
nonempty face has affine dimension equal to its rank. Up to order
and congruence at unit edge length, each such polytope factors uniquely
as an orthogonal Cartesian product of indecomposable factors. Every
regular polygon other than the square is indecomposable, so every
dimension at least three contains infinitely many products.
In each dimension at least three there are only finitely many other
indecomposable factors, and their two-faces are polygons $\{p\}$ with
$p\in\mathcal D=\{3,4,5,5/2,6,8,8/3,10,10/3\}$. The reflections in the
perpendicular bisectors of the edges at a vertex generate a finite
reflection group that acts transitively on the vertices, and the
metric simplex on the neighbours of one vertex determines the
realization and its incidences up to congruence. Conversely, a basis of
unit edge directions is the vertex star of such a polytope exactly when
its reflections generate a finite group and the stabilizer of the
candidate vertex permutes the basis. We classify the indecomposable
types by this reflection group. The classical families are given by
explicit formulas in every rank; the types with group $E_6$, $E_7$ or
$E_8$ are counted with marked Coxeter diagrams and are all convex; an
exhaustive search in exact arithmetic finds the remaining exceptional
types. We give chamber coordinates, edge lengths and face numbers for
every indecomposable type, and generating functions for the numbers of
products with such two-faces.}

\maketitle

\section{Introduction}

Uniform polytopes are classically constructed as orbits of reflection
groups, by Wythoff's construction as developed by Coxeter and others
\cite{CoxeterWythoff,Coxeter,Shephard,Johnson,Maxwell}. In rank three,
the census of Coxeter, Longuet-Higgins and Miller, completed by
Skilling \cite{CLHM,Skilling}, lists all uniform polyhedra, convex and
nonconvex. In rank four, M\"oller's classification includes the convex
uniform polytopes \cite{MollerThesis,Moller}, and Coxeter describes how
the metric vertex figure determines a convex uniform four-polytope
\cite[p.~3]{CoxeterSemi3}. This paper classifies, in every dimension,
the uniform polytopes whose vertex figures are simplices, convex and
nonconvex alike.

The main tool is a realization criterion for the edge directions at a
single vertex (Theorem~\ref{thm:proper}). A basis of unit vectors is
the outgoing edge star of a simple uniform polytope exactly when the
reflections in these vectors generate a finite group and the stabilizer
of the proposed vertex permutes the vectors. These data determine the
entire face poset, also for nonconvex realizations. Generating sets of
finite reflection groups have been studied through their root supports
and the arrangements of their reflecting hyperplanes
\cite{CameronSeidelTsaranov,Felikson}. Here the additional stabilizer
condition reduces the classification to an explicit analysis in each
finite reflection group.

Every simple uniform polytope is a product of segments, regular
polygons and indecomposable factors of dimension at least three, in a
unique way. There are $20$, $65$, $30$, $55$, $86$ and $120$
indecomposable factors in dimensions $3,\ldots,8$, and
$\binom n3+\lfloor n^2/4\rfloor+4n-6$ in each dimension $n\ge9$
(Theorem~\ref{thm:main}). In rank three these are the simple members of
the census \cite{CLHM,Skilling}: nine convex and eleven nonconvex
uniform polyhedra with three faces at each vertex, prisms excluded.
In separate work, in preparation, we classify all uniform polytopes
in dimensions four and five. The classification of the simple ones
given here is independent of that work.

Section~\ref{sec:definitions} states the main theorem.
Sections~\ref{sec:development}--\ref{sec:factorization} derive the
realization criterion from the edge reflections, characterize convexity,
and reduce the problem to indecomposable factors.
Sections~\ref{sec:classical}--\ref{sec:computation} classify these
factors by their reflection groups: by hand for the classical groups and
for $E_6,E_7,E_8$, and by an exact computer search for $H_3$, $F_4$
and $H_4$. Section~\ref{sec:chambercoordinates} gives coordinates and
face numbers, and Section~\ref{sec:products} counts the products.

\section{Definitions and main theorem}\label{sec:definitions}

\subsection{Abstract polytopes}
A finite \emph{abstract $n$-polytope} \cite[Sec.~2A]{McMullenSchulte}
is a finite partially ordered set $P$, whose elements are called faces,
with the following properties. It has a least face $\varnothing$ and a
greatest face, also denoted $P$. Every \emph{flag}, that is, every
maximal chain, has $n+2$ faces, so each face $F$ has a rank
$\rk F\in\{-1,\ldots,n\}$. For faces $F\le G$ the \emph{section}
$[F,G]$ consists of the faces $H$ with $F\le H\le G$. The
\emph{diamond property} requires that a section $[F,G]$ with
$\rk G-\rk F=2$ contains exactly two faces other than $F$ and $G$.
Finally $P$ is \emph{strongly flag-connected}: in every section, any
two flags of the section are joined by a sequence of flags of the
section in which consecutive flags differ in exactly one face. Every
section is then an abstract polytope.

Faces of ranks $0$, $1$, $2$ and $n-1$ are vertices, edges, two-faces
and facets. The \emph{vertex figure} at a vertex $v$ is the section
$[v,P]$. A polytope is \emph{simple} if each vertex figure is the
Boolean lattice of subsets of an $n$-element set, equivalently the
face poset of an $(n-1)$-simplex. The atoms of $[v,P]$ are then the $n$
edges at $v$, and the $k$-faces through $v$ correspond to the
$k$-subsets of these edges. Each face $F$ of a simple polytope is
simple, since $[v,F]$ is an interval of $[v,P]$. The graph of each
face is connected: two flags of $[\varnothing,F]$ that differ only in
their vertices share their edge, so a sequence of flags as above
traces an edge path.

\subsection{Realizations}
\begin{definition}[Realization]\label{def:realization}
A \emph{vertex realization} of $P$ places its vertices in a Euclidean
space. Write $V(F)$ for the set of placed vertices of a face $F$.
Throughout we require:
\begin{enumerate}[label=(\roman*)]
\item distinct vertices have distinct positions;
\item distinct faces have distinct vertex sets;
\item each nonempty face satisfies $\dim\aff V(F)=\rk F$.
\end{enumerate}
Here $\aff$ denotes the affine span. The ambient space is $\aff V(P)$.
Edges are drawn as segments and two-faces as closed polygons; they may
cross one another, and such crossings create no new incidences. A
realization is \emph{convex} if $F\mapsto V(F)$ is an isomorphism from
the face poset of $P$ onto the face lattice of the convex polytope
$\conv V(P)$, each face of the latter being recorded by its vertex set.
\end{definition}

A \emph{symmetry} of a realization is an isometry of the ambient space
that permutes the vertices and thereby induces an automorphism of $P$.
The symmetries form a finite group, which acts faithfully on the
vertices because these span the ambient space. A realized polygon is
\emph{regular} if its symmetry group is transitive on its flags.

\begin{definition}[Uniform realization]\label{def:uniform}
Points and segments are uniform. A realized polygon is \emph{uniform}
if it is regular. A realization of rank at least three is
\emph{uniform} if its symmetry group is transitive on the vertices and
every proper nonempty face is uniform in its affine span.
\end{definition}

\subsection{Polygons and edge lengths}
An abstract $2$-polytope is a cycle of vertices and edges, and (iii)
excludes the digon. In a regular polygon the symmetry group fixes the
centroid of the vertices, so the vertices lie on a circle and the
edges have equal length. The two neighbours of a vertex are distinct
points of this circle at the same distance from it, hence they lie at
angles $\pm\delta$ from it for a fixed $\delta$, and following the
cycle advances the angle by $\delta$ at each step. Thus the regular
polygons are the polygons $\{a/b\}$ with $\gcd(a,b)=1$ and $0<b<a/2$:
the $a$ vertices are equally spaced on a circle and each edge joins a
vertex to the $b$th next one. The polygon is convex exactly when
$b=1$. We call $p=a/b$ the \emph{label} of the polygon, and of any
two-face realized by it.

In a simple uniform polytope, any two edges at a vertex lie in a
common two-face, which is a regular polygon, so they have the same
length. As the graph is connected, all edges have the same length. We
normalize it to one and classify realizations up to congruence, that
is, up to isometries respecting the face posets; reflections are
allowed. This is the same as classifying up to similarity.

\subsection{Products and counting sequences}
The \emph{orthogonal Cartesian product} of two realizations lies in the
orthogonal sum of their ambient spaces. Its vertices are the pairs of
vertices, its nonempty faces are the pairs $(F,G)$ of nonempty faces,
of rank $\rk F+\rk G$ and ordered componentwise, and there is one empty
face. A realization of positive dimension is \emph{indecomposable} if
it is not congruent to a product of two realizations of positive
dimension. The point counts as the empty product. A segment is
indecomposable, and so is every regular polygon except the square,
which is the product of two segments.

Write $f_k$ for the number of $k$-faces, and put
\[
\C=\{3,4,5,6,8,10\},\qquad
\D=\C\cup\{5/2,8/3,10/3\}.
\]
For $n\ge3$ let $\alpha_n$, $\beta_n$ and $\gamma_n=\alpha_n+\beta_n$
be the numbers of convex, nonconvex and all indecomposable simple
uniform polytopes of dimension $n$, up to congruence. These numbers are
finite by the theorem below. Products of a regular polygon with $n-2$
segments give infinitely many simple uniform polytopes in each
dimension $n\ge2$, so we count products with restricted two-faces:
$\widetilde\gamma_n$ is the number of simple uniform $n$-polytopes all
of whose two-face labels lie in $\D$, $\widetilde\alpha_n$ is the
number of convex ones among them, and
$\widetilde\beta_n=\widetilde\gamma_n-\widetilde\alpha_n$. The convex
ones have all labels in $\C$, because convex polygons have integral
labels.

\begin{theorem}[Classification and enumeration]\label{thm:main}
The finite simple uniform polytopes have the following properties.
\begin{enumerate}
\item In positive dimension, the metric simplex spanned by the
neighbours of one vertex determines the realization, including its
face poset, up to congruence (Corollary~\ref{cor:symmetry}).
\item Every simple uniform polytope has a unique orthogonal
factorization into segments, regular polygons other than the square,
and indecomposable factors of dimension at least three. All two-face
labels of the latter factors lie in $\D$, and in $\C$ if the factor is
convex (Theorem~\ref{thm:factor}).
\item The numbers of indecomposable types in dimensions $3$ through $8$
are
\[
\begin{array}{c|rrrrrr}
n&3&4&5&6&7&8\\\hline
\alpha_n&9&19&16&30&45&57\\
\beta_n&11&46&14&25&41&63\\
\gamma_n&20&65&30&55&86&120.
\end{array}
\]
For $n=5$ and for all $n\ge9$,
\begin{align*}
\alpha_n&=\lfloor n^2/4\rfloor+3n-5,\\
\beta_n&=\binom n3+n-1,\\
\gamma_n&=\binom n3+\lfloor n^2/4\rfloor+4n-6.
\end{align*}
Table~\ref{tab:reflectiongroups} refines these counts by reflection
group, and Section~\ref{sec:classical} parametrizes the classical
types explicitly.
\item If the intrinsic reflection group (defined in
Section~\ref{sec:development}) is $E_6,E_7$, or $E_8$, then the
realization is convex (Corollary~\ref{cor:ADEconvex}). There are
$8,17,22$ such types, respectively
(Corollary~\ref{cor:Eanalyticalcounts}).
\item Define the factor multiplicities
\[
 a_1=d_1=1,\quad a_2=5,\quad d_2=8,\qquad
 a_r=\alpha_r,\quad d_r=\gamma_r\quad(r\ge3).
\]
Then
\begin{align*}
 \sum_{n\ge0}\widetilde\alpha_n t^n
   &=\prod_{r\ge1}(1-t^r)^{-a_r},\\
 \sum_{n\ge0}\widetilde\gamma_n t^n
   &=\prod_{r\ge1}(1-t^r)^{-d_r}.
\end{align*}
\end{enumerate}
\end{theorem}

\section{Edge reflections}\label{sec:development}

Throughout this section $P$ is a finite simple realization of
dimension $n\ge1$ that satisfies Definition~\ref{def:realization} and
whose two-faces are regular polygons. Every simple uniform polytope is
of this kind, and Proposition~\ref{prop:uniform} shows the converse.
As in Section~\ref{sec:definitions}, all edges have the same length,
which we normalize to one. The \emph{outgoing star} at a vertex is the
set of displacements to its $n$ neighbours. These are $n$ distinct unit
vectors, because two edges at a vertex lie in a common regular polygon.

Place a vertex at $0$ and let $U=\{u_1,\ldots,u_n\}$ be its star. Let
$p_{ij}$ be the label of the two-face through the edges $u_i$ and
$u_j$. The interior angle of the polygon $\{p\}$ is $\pi-2\pi/p$, so
the Gram matrix of $U$ is
\begin{equation}\label{eq:gram}
 B_{ii}=1,\qquad B_{ij}=\langle u_i,u_j\rangle
 =-\cos(2\pi/p_{ij})\quad(i\ne j).
\end{equation}
Since $B_{ij}=1-\|u_i-u_j\|^2/2$, the matrix $B$ and the metric of
the neighbour simplex $\conv U$ determine each other.

\begin{lemma}[Continuation]\label{lem:continuation}
Let $r_i(x)=x-2\langle x,u_i\rangle u_i$ be the reflection in
$u_i^\perp$.
\begin{enumerate}[label=(\alph*)]
\item The outgoing star at the neighbour $u_i$ is $r_iU$. If a face
$F$ contains the edge from $0$ to $u_i$ and its edge directions at $0$
are the $u_j$ with $j\in J$, then its edge directions at $u_i$ are the
$r_iu_j$ with $j\in J$.
\item An isometry of the ambient space that maps a vertex $v$ to a
vertex $v'$, and whose linear part maps the star at $v$ onto the star
at $v'$, is a symmetry of $P$.
\item The reflection $S_i(x)=u_i+r_ix$ in the perpendicular bisector
of the edge from $0$ to $u_i$ is a symmetry of $P$.
\end{enumerate}
\end{lemma}
\begin{proof}
(a) Let $j\ne i$ and let $G$ be the two-face through the edges $u_i$
and $u_j$. It is a regular polygon, and the restriction of $S_i$ to
its plane is the symmetry of $G$ that exchanges $0$ and $u_i$. Hence
the neighbour of $u_i$ in $G$ other than $0$ is $S_i(u_j)=u_i+r_iu_j$.
Every edge at $u_i$ other than the edge to $0$ spans with that edge a
two-face, which contains exactly two edges at $0$, namely $u_i$ and
some $u_j$. Since the vertex figures at $0$ and $u_i$ are Boolean,
distinct edges at $u_i$ give distinct indices $j$. So the star at
$u_i$ consists of $-u_i=r_iu_i$ and the vectors $r_iu_j$ with $j\ne i$.
If $i,j\in J$, then $G$ is a face of $F$, so $r_iu_j$ is an edge
direction of $F$ at $u_i$. As $F$ is simple of rank $|J|$, it has
exactly $|J|$ edges at $u_i$, and these are the $r_iu_j$ with $j\in J$.

(b) Let $g$ be such an isometry, with linear part $\bar g$. By (a),
applied at each vertex, the star at a neighbour $w+u$ of a vertex $w$
is the image of the star at $w$ under the reflection $r_u$ in
$u^\perp$. Since $\bar g r_u\bar g^{-1}=r_{\bar gu}$, the map $g$
carries the neighbours of $v$ to the neighbours of $v'$, and $\bar g$
carries their stars onto the corresponding stars. By induction along
edge paths, $g$ maps vertices to vertices and edges to edges. The graph
is connected and finite, so $g$ permutes the vertices, and the same
holds for $g^{-1}$.

Now let $F$ be a face through $v$, and let $F'$ be the face through
$v'$ whose edge directions at $v'$ are the images under $\bar g$ of
those of $F$ at $v$. By the second statement of (a), the edge
directions of $F$ and of $F'$ propagate along the edges of these faces
by the same rule. As the graph of $F$ is connected, $g$ maps $V(F)$
into $V(F')$, and likewise $g^{-1}$ maps $V(F')$ into $V(F)$. So
$gV(F)=V(F')$, and $F'$ is determined by $F$ by
Definition~\ref{def:realization}(ii). The map $F\mapsto F'$ is a
bijection of the faces, with inverse induced by $g^{-1}$. It preserves
incidence: if $F\le G$, then at a vertex $w$ of $F$ the edge directions
of $F$ are among those of $G$, so the same holds for $F'$ and $G'$ at
$g(w)$, and $F'\le G'$ because the vertex figure at $g(w)$ is Boolean.

(c) The map $S_i$ sends $0$ to $u_i$, and its linear part $r_i$ sends
$U$ onto the star $r_iU$ at $u_i$ by (a). Now apply (b).
\end{proof}

\begin{lemma}\label{lem:spans}
The star $U$ is a basis of the ambient space. For a face $F$ through
$0$ with edge directions $u_j$, $j\in J$, the affine span of $V(F)$ is
$\Span\{u_j:j\in J\}$. For nonempty faces, $F\le G$ if and only if
$V(F)\subseteq V(G)$.
\end{lemma}
\begin{proof}
A reflection whose normal lies in $\Span U$ preserves $\Span U$. By
Lemma~\ref{lem:continuation}(a), all stars and hence all vertices
reached along edge paths from $0$ lie in $\Span U$. The vertices span
an $n$-dimensional affine space by
Definition~\ref{def:realization}(iii), so the $n$ vectors of $U$ form
a basis. The same argument inside $F$ shows that $V(F)$ lies in
$\Span\{u_j:j\in J\}$, which it must then span by (iii).

Let $V(F)\subseteq V(G)$ with $F$ nonempty, and translate a vertex of
$F$ to $0$. Each edge direction of $F$ at $0$ lies in $\aff V(G)$,
which is spanned by the edge directions of $G$. As $U$ is a basis,
the edge directions of $F$ are among those of $G$, and $F\le G$ because
the vertex figure is Boolean. The converse is clear.
\end{proof}

\subsection{The intrinsic reflection group}
By Lemma~\ref{lem:continuation}(c) the reflections $S_1,\ldots,S_n$
are symmetries, so they generate a finite group. For $g$ in this
group, the neighbours of the vertex $g0$ are the points $gu_i=gS_i0$,
which lie in the orbit of $0$. As the graph is connected, this orbit
is the whole vertex set.

Every symmetry fixes the centroid of the vertices. Translate the
centroid to the origin and let $y$ be the position of the initial
vertex. Each $S_i$ now fixes the origin, so it equals its linear part
$r_i$, and $r_iy=y+u_i$ gives
\begin{equation}\label{eq:y}
 \langle y,u_i\rangle=-\tfrac12\quad(1\le i\le n),\qquad
 \W=\langle r_1,\ldots,r_n\rangle,
\end{equation}
where $\W$ is finite and $\W y$ is the vertex set. We call $\W$ the
\emph{intrinsic reflection group} and $y$ the \emph{seed}. The outgoing
star at a vertex $wy$ is $wU$, so the reflections in the star at any
vertex generate the same group $\W$.

\begin{proposition}\label{prop:uniform}
A finite simple realization satisfying
Definition~\ref{def:realization} is uniform if and only if its
two-faces are regular polygons.
\end{proposition}
\begin{proof}
Necessity is part of Definition~\ref{def:uniform}. Conversely, let the
two-faces be regular. In rank at most two there is nothing to prove.
In higher rank, $\W$ consists of symmetries and is transitive on the
vertices. A proper face of rank at most two is a point, a segment or a
regular polygon. A proper face of rank at least three is a simple
realization in its affine span whose two-faces are regular, so it is
uniform by induction on the rank.
\end{proof}

Since $U$ is a basis, \eqref{eq:y} determines $y$, and the squared
circumradius is
$\rho^2=\|y\|^2=\tfrac14\mathbf1^{\mathsf T}B^{-1}\mathbf1$, where
$\mathbf1$ is the all-ones vector. The points of $U$ lie on the unit
sphere and on the hyperplane $\langle y,x\rangle=-1/2$, so the
neighbour simplex has circumradius $R$ with $R^2=1-1/(4\rho^2)$.

\section{Reconstruction from the vertex star}\label{sec:criterion}

We now start from a basis $U$ of unit vectors, define $y$ and $\W$ by
\eqref{eq:y}, and attach the star $wU$ to the point $wy$. This is
consistent only if the elements of $\W$ that fix $y$ preserve $U$. The
next theorem shows that this condition and finiteness are also
sufficient, and that they determine all faces.

\begin{theorem}[Proper-star criterion]\label{thm:proper}
Let $U=\{u_1,\ldots,u_n\}$ be a basis of unit vectors and define $y$
and $\W$ by \eqref{eq:y}. There is a finite simple uniform
realization with vertex $y$ and outgoing star $U$ if and only if $\W$
is finite and the stabilizer $H=\{w\in\W:wy=y\}$ satisfies
\begin{equation}\label{eq:proper}
 hU=U\quad\text{for all } h\in H.
\end{equation}
The realization is then unique. Its nonempty faces are the sets
\begin{equation}\label{eq:faces}
 w\W_J y\qquad (w\in\W,\ J\subseteq[n]),\qquad
 \W_J=\langle r_j:j\in J\rangle,
\end{equation}
where $[n]=\{1,\ldots,n\}$; incidence is inclusion and the rank of
$w\W_Jy$ is $|J|$.
\end{theorem}
\begin{proof}
\emph{Necessity.} Section~\ref{sec:development} shows that $\W$ is
finite and consists of symmetries. A symmetry that fixes the vertex $y$
permutes its neighbours, so $hU=U$ for $h\in H$.

\emph{The graph.} Conversely, let $\W$ be finite and assume
\eqref{eq:proper}. Take the orbit $\W y$ as vertex set and join $wy$
to $wr_iy=wy+wu_i$ for all $w\in\W$ and $i\in[n]$. If $wy=w'y$, then
$w'=wh$ with $h\in H$, so $w'U=wU$. Hence each vertex $wy$ has exactly
the $n$ neighbours $wy+wu_i$, and its star is $wU$. Adjacency is
symmetric because $wr_iy$ is joined to $(wr_i)r_iy=wy$, and the graph
is connected because the $r_i$ generate $\W$.

\emph{The faces.} Put $F_J=\W_Jy$ and $E_J=\Span\{u_j:j\in J\}$, and
take as faces the empty set and the sets $wF_J$. We note four
properties.
\begin{enumerate}[label=(\alph*)]
\item $\aff F_J=y+E_J$. Indeed $\W_J$ fixes $E_J^\perp$ pointwise, so
$F_J\subseteq y+E_J$, and $F_J$ contains $y$ and the points $y+u_j$
with $j\in J$.
\item The faces containing $y$ are the sets $F_J$. Indeed, if
$y\in wF_J$, then $y=way$ for some $a\in\W_J$, so $h=wa$ lies in $H$.
By \eqref{eq:proper}, $h$ maps $\{u_j:j\in J\}$ onto
$\{u_j:j\in J'\}$ for some $J'$, hence $h\W_Jh^{-1}=\W_{J'}$ and
$wF_J=h\W_Jy=F_{J'}$.
\item $F_I\subseteq F_J$ if and only if $I\subseteq J$. One direction
holds because $\W_I\subseteq\W_J$, the other by (a) and the
independence of $U$.
\item The neighbours of a vertex $ay$ of $F_J$, $a\in\W_J$, that lie
in $F_J$ are the points $ar_jy$ with $j\in J$. For $a=1$ this holds
because $y+u_i\in F_J\subseteq y+E_J$ forces $i\in J$; the general
case follows by applying $a$. So the graph induced on $F_J$ is
connected and regular of degree $|J|$.
\end{enumerate}
By (b) and (c), the faces containing $y$ form the Boolean lattice of
subsets of $[n]$ under inclusion, and $F_J$ has rank $|J|$ there. As
$\W$ is transitive on the vertices, the same holds at every vertex.

\emph{The polytope axioms.} The least face is $\varnothing$ and the
greatest is $F_{[n]}=\W y$. Every nonempty face contains a vertex, so
every flag passes through a vertex and continues in the Boolean
lattice above it. Thus all flags have $n+2$ faces and $wF_J$ has rank
$|J|$. A section $[F,G]$ with $F\ne\varnothing$ is an interval of a
Boolean lattice, which has the diamond property and connected flags.
A section $[\varnothing,G]$ with $G$ an edge has two vertices, which
gives the remaining diamonds. For flag-connectedness of a section
$[\varnothing,G]$, let two of its flags contain the vertices $v$ and
$v'$, and choose an edge path from $v$ to $v'$ in $G$, which exists by
(d). Inside the Boolean interval $[v,G]$, change the first flag until
it contains the first edge of the path. Replacing $v$ by the other
endpoint of this edge changes one face. Continue along the path and
finish inside $[v',G]$. So the faces form an abstract $n$-polytope,
which is simple.

\emph{Realization and uniformity.}
Condition (i) of Definition~\ref{def:realization} holds by
construction, (ii) because faces are vertex sets, and (iii) by (a).
By (a) and (d), a two-face is a cycle of unit edges whose vertices lie
on a circle, namely the intersection of its plane with the sphere of
radius $\|y\|$. It is therefore a regular polygon, as in
Section~\ref{sec:definitions}. The realization is uniform by
Proposition~\ref{prop:uniform}, and its star at $y$ is $U$.

\emph{Uniqueness.} Consider any simple uniform realization with vertex
$y$ and star $U$. By Section~\ref{sec:development} its vertex set is
$\W y$ and its star at $wy$ is $wU$. Let $F$ be its face through $y$
with edge directions $u_j$, $j\in J$. For $j\in J$, the symmetry $r_j$
maps $y$ to $y+u_j$ and, by Lemma~\ref{lem:continuation}(a), the edge
directions of $F$ at $y$ to those at $y+u_j$. Hence $r_j$ maps $F$ to
itself. So $\W_Jy\subseteq V(F)$, and $\W_Jy$ contains all neighbours
in $F$ of each of its points. As the graph of $F$ is connected,
$V(F)=\W_Jy$. Applying $\W$, the faces are the sets in
\eqref{eq:faces}, and incidence is inclusion by
Lemma~\ref{lem:spans}.
\end{proof}

We call a basis $U$ of unit vectors a \emph{proper star} if $\W$ is
finite and \eqref{eq:proper} holds.

Condition \eqref{eq:proper} cannot be dropped. In the sum-zero subspace
of $\R^4$, with coordinate vectors $e_i$, take
$y=(-1,0,0,1)/\sqrt2$ and
$U=\{(e_1-e_2)/\sqrt2,\,(e_2-e_4)/\sqrt2,\,(e_1-e_3)/\sqrt2\}$.
Then \eqref{eq:y} holds, and the reflections in $U$ are the
transpositions $(12),(24),(13)$, which generate the group $A_3$ of all
coordinate permutations. But $(23)$ fixes $y$ and sends
$(e_2-e_4)/\sqrt2$ to $(e_3-e_4)/\sqrt2\notin U$. The orbit $\W y$ is
the vertex set of a cuboctahedron, which has four edges at each vertex.

\subsection{Metric rigidity and full symmetry}
\begin{corollary}[Metric rigidity and symmetry]\label{cor:symmetry}
The metric of the neighbour simplex determines a simple uniform
realization up to congruence. If $K$ is the group of orthogonal maps
that permute $U$, then the full symmetry group is $\Gamma=\W K$, with
$\W\cap K=H$ and $|\Gamma|=|\W||K|/|H|$.
\end{corollary}
\begin{proof}
The metric determines the Gram matrix $B$, which determines $U$ up to
an orthogonal map. Then \eqref{eq:y} and \eqref{eq:faces} determine
the vertices and the faces. A map in $K$ fixes $y$ by \eqref{eq:y},
normalizes $\W$, and preserves the family \eqref{eq:faces}, so it is a
symmetry. Conversely, every symmetry can be composed with an element
of $\W$ so as to fix $y$, and then it permutes $U$. Thus $K$ is the
stabilizer of $y$ in $\Gamma$, and $\W\cap K=H$ by \eqref{eq:proper}.
The order formula follows.
\end{proof}

\subsection{Face numbers}\label{sec:facecounts}
\begin{proposition}[Face numbers]\label{prop:facecounts}
For a proper star, put $N=|\W y|$ and $v_J=|\W_Jy|$. Then, for
$0\le k\le n$,
\begin{equation}\label{eq:fv}
 f_k=N\sum_{\substack{J\subseteq[n]\\|J|=k}}\frac1{v_J},
 \qquad N=\frac{|\W|}{|H|},\qquad
 v_J=\frac{|\W_J|}{|\W_J\cap H|}.
\end{equation}
\end{proposition}
\begin{proof}
Give each incident pair of a vertex and a $k$-face $F$ the weight
$1/|V(F)|$. The total weight is $f_k$. At each of the $N$ vertices
the $k$-faces are indexed by the $k$-subsets $J$, and the face indexed
by $J$ has $v_J$ vertices. The two expressions for $N$ and $v_J$ are
orbit sizes.
\end{proof}

\section{Reflection groups and convexity}\label{sec:convexity}
\subsection{Chambers and stabilizers}\label{sec:reflectionfacts}
We use the following standard facts about a finite group $\W$
generated by reflections of a Euclidean space
\cite[Chap.~1]{Humphreys}\cite{Steinberg}. The \emph{unit roots} are
the two unit normals of each mirror, and $\W$ permutes them. We assume
that they span the space. The mirrors cut the space into open cones
whose closures are the \emph{chambers}. A chamber is a simplicial cone,
and its inward unit wall normals $\xi_1,\ldots,\xi_n$ are the
\emph{simple roots}. The reflections $s_i$ in the walls generate $\W$,
and every orbit meets the chamber in exactly one point. Let $m_{ij}$
be the order of $s_is_j$ for $i\ne j$, so that
$\langle\xi_i,\xi_j\rangle=-\cos(\pi/m_{ij})$. The relations
$s_i^2=1$ and $(s_is_j)^{m_{ij}}=1$ present $\W$. The \emph{Coxeter
diagram} has a node for each wall and a bond between the nodes $i,j$
with $m_{ij}\ge3$, labelled $m_{ij}$ unless $m_{ij}=3$. The group is
irreducible exactly when its diagram is connected;
Table~\ref{tab:reflectiongroups} lists the irreducible types. The
stabilizer of a point is generated by the reflections in the mirrors
through it. For a point $x$ of the chamber, it is generated by the
$s_i$ with $\langle x,\xi_i\rangle=0$. Stabilizers of points are called
parabolic subgroups; the subgroups $\W_J$ in \eqref{eq:faces} need not
be parabolic. Finally, every reflection in $\W$ is conjugate to a wall
reflection.

The next lemma shows that the star of a simple uniform polytope
generates all unit roots of its intrinsic group.

\begin{lemma}[Root closure]\label{lem:allroots}
Let $u_1,\ldots,u_n$ be unit vectors whose reflections
$r_{u_1},\ldots,r_{u_n}$ generate a finite group $\W$. Then
$\W\{u_1,\ldots,u_n\}$ is the set of all unit roots of $\W$.
\end{lemma}
\begin{proof}
Each $wu_i$ is a unit normal of the mirror of $wr_{u_i}w^{-1}$, hence a
unit root. For the converse, call two nodes of the Coxeter diagram
equivalent if they are joined by a path of bonds with odd labels. If
$m_{ij}$ is odd, then $s_i$ and $s_j$ are conjugate in the dihedral
group they generate, so equivalent nodes give conjugate wall
reflections. Let $A$ be an equivalence class. Mapping $s_i$ to $-1$
for $i\in A$ and to $1$ otherwise respects the defining relations of
$\W$, since $m_{ij}$ is even whenever exactly one of $i,j$ lies in
$A$. This defines a character $\chi_A$ of
$\W$. Every reflection is conjugate to some wall reflection $s_i$, and
$\chi_A$ takes the value $-1$ on it exactly when $i\in A$. As the
$r_{u_i}$ generate $\W$, some $r_{u_i}$ has $\chi_A=-1$ and is
therefore conjugate to the $s_j$ with $j\in A$. So every reflection is
conjugate to some $r_{u_i}$, and its mirror has unit normals $\pm wu_i$
for some $w\in\W$. Both signs occur in $\W\{u_1,\ldots,u_n\}$ because
$r_{u_i}u_i=-u_i$.
\end{proof}

\subsection{The stabilizer test}
Let $U$ be a basis of unit vectors with finite group $\W$, and let
$\Phi=\W U$ be its set of unit roots. For
$\xi=\sum_ia_iu_i\in\Phi$, \eqref{eq:y} gives
\begin{equation}\label{eq:roots}
\langle y,\xi\rangle=-\tfrac12\sum_i a_i,
\qquad r_\xi y-y=\Bigl(\sum_i a_i\Bigr)\xi.
\end{equation}
So the stabilizer $H$ of $y$ is generated by the reflections in the
roots whose coordinate sum is zero. Applying these reflections to the
$n$ vectors of $U$ decides \eqref{eq:proper} without listing the group
elements.

\subsection{Convexity}
Let $Q=\conv(\W y)$. The face of $Q$ \emph{exposed} by a vector $z$ is
the set of points of $Q$ that maximize $\langle z,x\rangle$. The
\emph{tangent cone} of $Q$ at a vertex $y$ is $\cone(Q-y)$, the set
of nonnegative combinations of the displacements from $y$; its extreme
rays are the directions of the edges of $Q$ at $y$.

\begin{lemma}[Faces of a reflection orbit]\label{lem:orbitface}
Let $\W$ be a finite reflection group and $x$ a point. The vertices of
the face of $\conv(\W x)$ exposed by $z$ form one orbit under the
stabilizer $\W_z$ of $z$. Each edge of $\conv(\W x)$ joins a vertex to
its image under a reflection of $\W$.
\end{lemma}
\begin{proof}
The points of $\W x$ lie on a sphere, so all of them are vertices.
Choose a chamber containing $z$, with simple roots $\xi_i$, and let
$x_0$ be the point of $\W x$ in this chamber. If a point $p$ of the
orbit lies outside the chamber, then $\langle p,\xi_i\rangle<0$ for
some $i$, and
$\langle s_ip,z\rangle-\langle p,z\rangle
=-2\langle p,\xi_i\rangle\langle\xi_i,z\rangle\ge0$,
with equality exactly when the wall of $\xi_i$ contains $z$. The same
computation with an interior point of the chamber in place of $z$
gives a strict increase, so repeating the step leads to $x_0$ after
finitely many reflections. Hence $x_0$ maximizes
$\langle z,\cdot\rangle$ on the orbit, and $p$ is a maximizer exactly
when it reaches $x_0$ through reflections in walls containing $z$.
These reflections generate $\W_z$, so the maximizers are the points of
$\W_zx_0$. For an edge, $\W_z$ is transitive on the two endpoints, so
one of its generating reflections exchanges them.
\end{proof}

\begin{proposition}[Convexity test]\label{prop:convex}
A proper star $U$ gives a convex realization if and only if every root
$\xi=\sum_ia_iu_i\in\Phi$ satisfies
\begin{equation}\label{eq:convex}
      \Bigl(\sum_i a_i\Bigr)a_j\ge0\qquad (1\le j\le n).
\end{equation}
\end{proposition}
\begin{proof}
By Lemma~\ref{lem:orbitface}, each edge of $Q$ at $y$ ends at a point
$r_\xi y$ with $\xi\in\Phi$, so the displacements $r_\xi y-y$ generate
the tangent cone of $Q$ at $y$. By \eqref{eq:roots}, condition
\eqref{eq:convex} says that these displacements lie in $\cone(U)$. As
$u_i=r_iy-y$, condition \eqref{eq:convex} holds if and only if the
tangent cone equals $\cone(U)$.

Assume this. The edges of $Q$ at $y$ point along the extreme rays of
$\cone(U)$, that is, along the $u_i$. The line $y+\R u_i$ meets the
sphere through the vertices only in $y$ and $y+u_i$, so the edges of
$Q$ at $y$ are the prescribed ones, and by transitivity this holds at
every vertex. In particular $Q$ is a simple polytope. Let $F$ be the
face of $Q$ through $y$ spanned by the edges $u_j$, $j\in J$. Then
$F=Q\cap(y+E_J)$ with $E_J=\Span\{u_j:j\in J\}$, and each $r_j$ with
$j\in J$ preserves $Q$ and $y+E_J$, hence $F$. So $\W_Jy$ lies in
$V(F)$ and contains all neighbours in $F$ of each of its points, and
$V(F)=\W_Jy$ because the graph of $F$ is connected. Thus the faces of
$Q$ are the sets \eqref{eq:faces}, and the realization is convex.

Conversely, in a convex realization the edges of $Q$ at $y$ are the
$n$ prescribed edges, so the tangent cone is $\cone(U)$.
\end{proof}

\begin{theorem}[Convex two-faces force convexity]\label{thm:convex2faces}
A finite simple uniform realization is convex if and only if all its
two-faces are convex.
\end{theorem}
\begin{proof}
The two-faces of a convex realization are faces of $Q$ with the same
edges, hence convex polygons. Conversely, suppose that all two-faces
are convex; we may assume $n\ge2$. Let $h$ be a linear functional with
distinct values on the vertices, and call a vertex a local minimum if
$h$ is larger at all its neighbours.

We claim that $h$ has only one local minimum. Let $a$ and $b$ be
neighbours of a vertex $v$ with smaller values of $h$. In the two-face
through these two edges, which is a convex polygon, $v$ is the maximum
of $h$, so the boundary path from $a$ to $b$ avoiding $v$ uses only
vertices below $v$. Now add the vertices in increasing order of $h$. A
local minimum starts a new connected component, and any other vertex
is attached to a single existing component, because its lower
neighbours are already connected to each other. The final graph is
connected, so there is exactly one local minimum. This is the argument
for unique sinks in
\cite[Theorem~5 and Lemma~6]{JoswigKaibelKoerner2002}.

Suppose that some vertex $x$ has $x-y\notin\cone(U)$. Then a
coordinate of $x-y$ in the basis $U$ is negative. A linear functional
$h$ that is positive on $U$ and sufficiently large on the
corresponding basis vector satisfies $h(x-y)<0$, and a small
perturbation makes its values on the vertices distinct. Then $y$ is a
local minimum but not the global one, a contradiction. So all vertices
lie in $y+\cone(U)$. In particular \eqref{eq:convex} holds, and the
realization is convex by Proposition~\ref{prop:convex}.
\end{proof}

\begin{corollary}\label{cor:ADEconvex}
Every finite simple uniform realization whose intrinsic reflection
group has type $A_n$, $D_n$, $E_6$, $E_7$, or $E_8$ is convex. A simple
uniform realization with two-face labels in $\D$ is convex if and
only if all its labels lie in $\C$.
\end{corollary}
\begin{proof}
The second statement follows from Theorem~\ref{thm:convex2faces},
because the convex polygons with label in $\D$ are those with label
in $\C$. For the first, all bonds of these diagrams have label $3$, so
twice the Gram matrix of the simple roots is integral. The wall
reflections therefore preserve the integer span of the simple roots,
which contains all unit roots because every unit root is the image of
a simple root under $\W$. Hence twice the inner product of any two
unit roots is an integer, and for two independent unit roots the inner
product is $0$ or $\pm\tfrac12$. By \eqref{eq:gram}, the two-face
labels of the star are then $4$, $3$ or $6$, and
Theorem~\ref{thm:convex2faces} applies.
\end{proof}

\section{Orthogonal factors and polygon labels}\label{sec:factorization}
The \emph{nonorthogonality graph} of a proper star $U$ has the vectors
of $U$ as vertices, and $u_i,u_j$ are adjacent when
$\langle u_i,u_j\rangle\ne0$, that is, when $p_{ij}\ne4$.

\begin{theorem}[Factorization]\label{thm:factor}
A simple uniform polytope is the orthogonal Cartesian product of the
simple uniform polytopes given by the connected components of its
nonorthogonality graph. These factors are indecomposable, and they are
the only factorization into indecomposable factors, up to order and
congruence. A component with one vector is a segment, a component with
two vectors is a regular polygon other than the square, and all labels
of a component with at least three vectors lie in $\D$.
\end{theorem}
\begin{proof}
\emph{Factorization.}
Let $U_1,\ldots,U_k$ be the components, with spans $E_i$ and reflection
groups $\W_i$. The ambient space is the orthogonal sum of the $E_i$,
and $\W=\prod_i\W_i$ acts componentwise. Write $y=\sum_iy_i$ with
$y_i\in E_i$. Then $\langle y_i,u\rangle=-1/2$ for $u\in U_i$, and the
stabilizer of $y$ is the product of the stabilizers of the $y_i$ in
the $\W_i$. An element of $\W_i$ fixing $y_i$ preserves $U$ and $E_i$,
hence $U_i$, so each $U_i$ is a proper star. The orbit $\W y$ and the
faces \eqref{eq:faces} are products of the corresponding orbits and
faces of the factors, with inclusion and rank taken componentwise.
This is the orthogonal Cartesian product.

\emph{Uniqueness.}
Suppose that a simple uniform polytope is the product of two
realizations of positive dimension. Its star is the union of their
stars, which lie in orthogonal subspaces, so each component of its
nonorthogonality graph lies in one of the two stars. Hence a polytope
with connected graph is indecomposable. In a factorization into
indecomposable factors, each factor has a connected graph by the first
part, and the stars of different factors are orthogonal. So the stars
of the factors are the components, and the factors are determined by
Theorem~\ref{thm:proper}.

\emph{Labels.}
Each $\W_i$ is irreducible: if $E_i$ is an orthogonal sum of two
invariant subspaces, each vector of $U_i$ lies in one of them, and the
connectedness of the component forces one subspace to be zero. For a
two-face with label $p=a/b$, the two edge directions make the angle
$\pi-2\pi b/a$, so the product of their reflections is a rotation by
$4\pi b/a$, of order $a/\gcd(a,2)$. Now let the component have at
least three vectors, and take a point on the two mirrors that lies on
no other mirror except those containing their intersection. Its
stabilizer is a parabolic subgroup of rank two that contains both
reflections. In the irreducible diagrams of rank at least three, all
bonds have labels $3$, $4$ or $5$, so this stabilizer is dihedral of
order $2m$ with $m\in\{2,3,4,5\}$, and the rotation above has order
dividing $m$. The possible orders and labels are
\[
\begin{array}{c|l}
\text{order}&\text{labels}\\\hline
2&4\\3&3,\ 6\\4&8,\ 8/3\\5&5,\ 5/2,\ 10,\ 10/3.
\end{array}
\]
Their union is $\D$. A component with two vectors is a regular polygon
with $p\ne4$, and the square is the product of two segments.
\end{proof}

By Theorem~\ref{thm:factor} the indecomposable types correspond to the
proper stars with connected graph, whose intrinsic groups are
irreducible. We count them group by group.

\begin{proposition}[Rank two]\label{prop:dihedralcounts}
For $m\ge3$, let $\gamma(I_2(m))$, $\alpha(I_2(m))$ and
$\beta(I_2(m))$ be the numbers of all, convex and nonconvex regular
polygons whose intrinsic group is the dihedral group $I_2(m)$ of order
$2m$. Then
\[
 \gamma(I_2(m))=\phi(m),\qquad
 \alpha(I_2(m))=1+\mathbf1_{m\text{ odd}},\qquad
 \beta(I_2(m))=\phi(m)-1-\mathbf1_{m\text{ odd}},
\]
where $\phi$ is Euler's totient function.
\end{proposition}
\begin{proof}
By the proof of Theorem~\ref{thm:factor}, the polygon $\{a/b\}$ has
$m=a/\gcd(a,2)$. So $a\in\{m,2m\}$ if $m$ is odd, and $a=2m$ if $m$ is
even. For fixed $a$ there are $\phi(a)/2$ admissible values of $b$,
since the residues coprime to $a$ come in pairs $b,a-b$. For odd $m$
this gives $\phi(m)/2+\phi(2m)/2=\phi(m)$ polygons, and for even $m$
it gives $\phi(2m)/2=\phi(m)$. The convex polygons are those with
$b=1$, one for each admissible $a$.
\end{proof}

Table~\ref{tab:reflectiongroups} gives the counts for all irreducible
groups. They are proved in Section~\ref{sec:classical} for the
classical groups, in Section~\ref{sec:exceptionalE} for $E_6$, $E_7$
and $E_8$, and in Section~\ref{sec:computation} for $H_3$, $F_4$ and
$H_4$. Summing the rows of each rank gives
Theorem~\ref{thm:main}(3).

\begin{table}[htbp]
\centering\small
\setlength{\tabcolsep}{3pt}
\begin{tabular}{llllrr}
\toprule Type&Rank&$|\W|$&$|\Phi|$&$\alpha(\W)$&$\beta(\W)$\\\midrule
$A_1$&1&2&2&1&0\\
$A_n$&$n\ge3$&$(n+1)!$&$n(n+1)$&$1+\lfloor n^2/4\rfloor$&0\\
$B_n=C_n$&$n\ge3$&$2^n n!$&$2n^2$&$n-1$&$\binom n3+n-1$\\
$D_4$&4&192&24&2&0\\
$D_n$&$n\ge5$&$2^{n-1}n!$&$2n(n-1)$&$2n-5$&0\\
$I_2(m)$&$2$, $m\ge3$&$2m$&$2m$&$1+\mathbf1_{m\text{ odd}}$&$\phi(m)-1-\mathbf1_{m\text{ odd}}$\\
$E_6$&6&$51\,840$&72&8&0\\
$E_7$&7&$2\,903\,040$&126&17&0\\
$E_8$&8&$696\,729\,600$&240&22&0\\
$F_4$&4&$1\,152$&48&3&8\\
$H_3$&3&120&30&4&8\\
$H_4$&4&$14\,400$&120&6&31\\\bottomrule
\end{tabular}
\caption{The finite irreducible reflection groups, with their orders
and numbers of unit roots, and the numbers $\alpha(\W)$ of convex and
$\beta(\W)$ of nonconvex indecomposable simple uniform polytopes with
intrinsic group $\W$. The rank-two row includes $A_2=I_2(3)$,
$B_2=I_2(4)$ and $G_2=I_2(6)$. Here $\phi$ is Euler's totient function
and $\mathbf1_E$ is one if $E$ holds and zero otherwise.}
\label{tab:reflectiongroups}
\end{table}

\section{The classical groups}\label{sec:classical}
The groups $A_n$, $B_n$ and $D_n$ are the only irreducible types of
rank greater than eight. Their unit roots are the two-coordinate roots
$(\pm e_i\pm e_j)/\sqrt2$ and, for $B_n$, the coordinate roots
$\pm e_i$, where the $e_i$ are the standard coordinate vectors. The
\emph{support graph} of a set of roots has the coordinate indices as
vertices and one edge $ij$ for each two-coordinate root in $e_i$ and
$e_j$; a sum and a difference on the same pair give two parallel
edges. In each type we rescale the seed to $z=\sqrt2\,y$. The distinct
values of the coordinates of $z$ are its \emph{levels}, and the
\emph{level sizes} are their multiplicities.

To decide when two stars are congruent we use the normalizer of the
reflection group.

\begin{lemma}[Normalizer]\label{lem:chambernormalizer}
Let $\W$ be a finite reflection group whose roots span the space. The
orthogonal maps that normalize $\W$ form the group generated by $\W$
and the orthogonal maps that permute the simple roots of a fixed
chamber. The latter correspond to the automorphisms of the Coxeter
diagram.
\end{lemma}
\begin{proof}
A normalizing map permutes the mirrors and hence the chambers.
Composing it with an element of $\W$, we may assume that it preserves
the fixed chamber. It then permutes the simple roots and preserves
their inner products, so it induces an automorphism of the labelled
diagram. Conversely, an automorphism of the diagram is a permutation
of the simple roots that preserves their Gram matrix. It extends
uniquely to an orthogonal map, which permutes the wall reflections and
so normalizes $\W$.
\end{proof}

\subsection{Type \texorpdfstring{$A_n$}{An}}
We realize $A_n$ on the sum-zero subspace of $\R^{n+1}$, with unit
roots $(e_i-e_j)/\sqrt2$.

\begin{proposition}[Type $A_n$]\label{prop:A}
Let $n\ge3$. The proper stars with intrinsic group $A_n$ are, up to
congruence, the stars
\[
 U=\{(e_i-e_j)/\sqrt2:\ z_j=z_i+1\},
\]
where the levels of $z$ are consecutive integers, up to a common
translation, and the level sizes from the lowest to the highest level
are $(1,n)$ or
\begin{equation}\label{eq:A}
(a,1^{\,n+1-a-b},b),\qquad 1\le a\le b,\quad a+b\le n.
\end{equation}
Here $1^q$ stands for $q$ levels of size one. Stars with different
level sizes are not congruent. All these types are convex, and their
number is $1+\lfloor n^2/4\rfloor$.
\end{proposition}
\begin{proof}
Let $U$ be a proper star with group $A_n$. Its $n$ roots are
independent, and the incidence vectors of the edges of a graph span a
space of dimension equal to the number of vertices minus the number of
components. So the support graph of $U$ is a spanning tree on the
$n+1$ coordinates.

For a root $(e_i-e_j)/\sqrt2$ of $U$, equation~\eqref{eq:y} reads
$z_j-z_i=1$. As the tree is connected, the levels are consecutive
integers up to a common translation. Let $m_0,\ldots,m_{k-1}$ be the
level sizes, from the lowest level to the highest. The stabilizer $H$
of $y$ consists of the permutations that preserve each level. The tree
joins each pair of consecutive levels by at least one edge, and $H$ is
transitive on the pairs of coordinates from two given levels. So
\eqref{eq:proper} forces $U$ to contain all roots $(e_i-e_j)/\sqrt2$
with $z_j=z_i+1$, and counting them gives
\begin{equation}\label{eq:leveltree}
\sum_{i=0}^{k-2}m_im_{i+1}=n=\sum_{i=0}^{k-1}m_i-1.
\end{equation}
For $k=2$ this says $(m_0-1)(m_1-1)=0$, so the level sizes are $(1,n)$
or $(n,1)$. For $k\ge3$, equation \eqref{eq:leveltree} is equivalent to
\[
\sum_{i=0}^{k-2}(m_i-1)(m_{i+1}-1)
+\sum_{i=1}^{k-2}(m_i-1)=0,
\]
so all levels except the lowest and the highest have size one, and
the level sizes are $(a,1^{\,n+1-a-b},b)$ with $a,b\ge1$ and
$a+b\le n$.

Conversely, for such level sizes the displayed set $U$ has $n$ roots
and connected support, so it is a basis whose reflections generate all
coordinate permutations. It satisfies \eqref{eq:y}, and $H$ preserves
it. So $U$ is a proper star with group $A_n$.

A congruence between two of these stars maps one seed to the other and
normalizes $A_n$. The diagram of $A_n$ has two automorphisms, so by
Lemma~\ref{lem:chambernormalizer} the normalizer is generated by the
coordinate permutations and $-I$. Permutations preserve the sequence of
level sizes and $-I$ reverses it. So the types correspond to the
sequences above up to reversal, that is, to $(1,n)$ and the sequences
\eqref{eq:A}. For $(1,n)$ all two-face labels are $3$, and the type is
the regular simplex. The number of pairs $(a,b)$ in \eqref{eq:A} is
$\sum_{a=1}^{\lfloor n/2\rfloor}(n-2a+1)=\lfloor n^2/4\rfloor$.
Convexity follows from Corollary~\ref{cor:ADEconvex}.
\end{proof}

\subsection{Type \texorpdfstring{$B_n$}{Bn}}
The unit roots of $B_n$ are the \emph{short} roots $\pm e_i$ and the
\emph{long} roots $(\pm e_i\pm e_j)/\sqrt2$ in $\R^n$; the names refer
to their lengths before normalization.

\begin{proposition}[Type $B_n$]\label{prop:B}
Let $n\ge3$. The proper stars with intrinsic group $B_n$ are, up to
congruence, the stars
\[
 U=\{(e_i-e_j)/\sqrt2:\ h_j=h_i+1\}\cup\{e_s\},
\]
where the heights $h_i=z_i+1/\sqrt2$ are consecutive integers, $s$ is
the only coordinate of height $0$, and the level sizes from the lowest
to the highest level are $(1,n-1)$ with $s$ on the first level,
$(n-1,1)$ with $s$ on the last level, or
\begin{equation}\label{eq:B}
(a,1^{\,n-a-b},b),\quad a,b\ge1,\quad a+b\le n-1,
\end{equation}
with $s$ on any level of size one. We call the level of $s$ the
\emph{marked} level. Different level sizes or marked levels give
different types. There are $\binom n3+2n-2$ types, and exactly the
$n-1$ types whose highest level is marked are convex.
\end{proposition}
\begin{proof}
Let $U$ be a proper star with group $B_n$. The long roots generate a
proper subgroup, whose elements change an even number of signs, so $U$
contains a short root. The group $B_n$ is transitive on the
coordinates, so the support graph of the long roots of $U$ is
connected and has at least $n-1$ edges. Hence $U$ has exactly one
short root, and its long roots form a spanning tree. Coordinate sign
changes are orthogonal maps normalizing $B_n$. Changing signs
successively along the tree, we make all long roots of $U$
differences, and a simultaneous sign change then makes the short root
positive, say $e_s$.

By \eqref{eq:y}, $h_j-h_i=1$ for each root $(e_i-e_j)/\sqrt2$ of $U$,
and $h_s=0$. So the heights are consecutive integers. Moreover
$z_i=h_i-1/\sqrt2$ is never zero, and $z_i\ne-z_j$ for all $i,j$,
because $\sqrt2$ is irrational. Therefore the stabilizer $H$ of $y$
consists of the permutations that preserve each level. As $U$ has
only one short root, the marked level has size one. As in the proof of
Proposition~\ref{prop:A}, $U$ contains all differences between
consecutive levels, the level sizes satisfy \eqref{eq:leveltree} with
$n-1$ in place of $n$, and all levels except the lowest and the
highest have size one. This gives the level sizes of the statement:
with two levels, the level of size one is marked, since $n-1\ge2$.

Conversely, for such data the long roots of the displayed set $U$
form a spanning tree. Their reflections generate the coordinate
permutations, and together with the reflection in $e_s$ they generate
$B_n$. The set $U$ is a basis satisfying \eqref{eq:y}, and $H$
preserves it. So $U$ is a proper star with group $B_n$.

The diagram of $B_n$ has no nontrivial automorphism, so by
Lemma~\ref{lem:chambernormalizer} a congruence between two of these
stars is a signed coordinate permutation. It maps differences to
differences, so its signs agree along each tree edge, and they are
positive because it maps the positive short root to a positive short
root. Such a permutation preserves the heights, hence the level sizes
and the marked level.

For the count, the two-level types contribute $2$. In \eqref{eq:B}
there are $n-a-b$ middle levels, and the lowest or highest level can
be marked if its size is one, so
\begin{equation}\label{eq:Bc}
\gamma(B_n)=2+\sum_{a+b\le n-1}
\bigl(n-a-b+\mathbf1_{a=1}+\mathbf1_{b=1}\bigr)
=\binom n3+2n-2.
\end{equation}
Indeed, a type with a marked middle level is determined by $a-1$,
$b-1$ and the numbers of middle levels below and above the marked one.
These are four nonnegative integers with sum $n-3$, which gives
$\binom n3$ types. A marked lowest level requires $a=1$ and allows
$n-2$ values of $b$, and similarly for a marked highest level.

Finally, if a level lies above the marked one, a root
$(e_s-e_j)/\sqrt2$ of $U$ has inner product $1/\sqrt2$ with $e_s$, and
by \eqref{eq:gram} the corresponding two-face is the star polygon
$\{8/3\}$. If the highest level is marked, the inner products of $e_s$
with the long roots of $U$ are $0$ or $-1/\sqrt2$, and those between
long roots are $0$ or $\pm1/2$. All labels then lie in $\{3,4,6,8\}$,
and the type is convex by Theorem~\ref{thm:convex2faces}. There is
one such type with two levels and one for each $a\le n-2$ in
\eqref{eq:B} with $b=1$, so $\alpha(B_n)=n-1$.
\end{proof}

\subsection{Type \texorpdfstring{$D_n$}{Dn}}
The unit roots of $D_n$ are the vectors $(\pm e_i\pm e_j)/\sqrt2$ in
$\R^n$. We write $t^{[a]}$ for $a$ coordinates equal to $t$.

\begin{proposition}[Type $D_n$]\label{prop:D}
Let $n\ge4$. Up to congruence, the proper stars with intrinsic group
$D_n$ have the seeds
\begin{align}
 z&=(0,1,\ldots,K-1,K^{[a]}),&& a=n-K,\quad 2\le K\le n-1,\label{eq:DI}\\
 z&=(\tfrac12,\tfrac12,\tfrac32,\ldots,K-\tfrac12,
     (K+\tfrac12)^{[a]}),&& a=n-K-1,\quad 2\le K\le n-2,\label{eq:DH}
\end{align}
and consist of all roots $(e_i-e_j)/\sqrt2$ with $z_j=z_i+1$ and all
roots $-(e_i+e_j)/\sqrt2$ with $z_i+z_j=1$. All these types are
convex. For $n\ge5$ the $2n-5$ seeds give different types. For $n=4$
the three seeds give two types.
\end{proposition}
\begin{proof}
Let $U$ be a proper star with group $D_n$. The group is transitive on
the coordinates, so the support graph of $U$ is connected. It has $n$
vertices and $n$ edges, so it contains exactly one cycle. Change signs
along a spanning tree so that the tree roots become differences. The
remaining root is then a sum, because a difference would depend
linearly on the tree roots.

By \eqref{eq:y}, the coordinates of $z$ differ by integers along the
tree, and the sum root shows that $2z_i$ is an integer for all $i$. So
the $z_i$ are all integers or all half-integers. All coordinate sign
changes normalize $D_n$, so we may now assume $z_i\ge0$ for all $i$.
By \eqref{eq:y}, a root of $U$ is then a difference
$(e_i-e_j)/\sqrt2$ with $z_j=z_i+1$ or a negative sum
$-(e_i+e_j)/\sqrt2$ with $z_i+z_j=1$. The sign changes have preserved
independence, so not all roots of $U$ are differences and $U$ contains
a negative sum. Hence two coordinates are $0$ and $1$, or two
coordinates are $\tfrac12$. As the support graph is connected, the
levels are $0,1,\ldots,K$ in the integral case and
$\tfrac12,\tfrac32,\ldots,K+\tfrac12$ in the half-integral case. The
stabilizer $H$ contains the permutations that preserve each level, so
\eqref{eq:proper} forces $U$ to contain all differences between two
consecutive levels that are joined by some difference of $U$, and
likewise for the negative sums.

\emph{Integral case.} The negative sums of $U$ join the levels $0$
and $1$. We claim that $U$ contains both the difference and the
negative sum on every pair of coordinates with values $0$ and $1$. If
at least two coordinates are zero, changing the signs of two of them
is an element of $H$ that exchanges the difference and the negative
sum on such a pair. If only one coordinate is zero, both kinds of
roots occur at it, since otherwise changing its sign would turn all
roots of $U$ into differences. In both cases the claim follows by
applying the permutations in $H$. Now count edges and vertices of the
support graph, which must be equal. With one coordinate on each level
there are $K+1$ vertices and $K+1$ edges. A further coordinate on a
level below $K$ adds one vertex and at least two edges. If $K\ge2$, a
further coordinate on level $K$ adds one vertex and one edge for each
coordinate on level $K-1$. If $K=1$, the count gives $2m_0m_1=m_0+m_1$
for the level sizes, hence $n=2$. So $K\ge2$, the levels below $K$
have size one, and the seed is \eqref{eq:DI}.

\emph{Half-integral case.} The negative sums of $U$ join coordinates
with value $\tfrac12$. So at least two coordinates have this value, and
$U$ contains the negative sums of all pairs of them. If $K\le1$, the
level sizes satisfy $\binom{m_0}2+m_0m_1=m_0+m_1$, with $m_1=0$ for
$K=0$, which gives $n=3$. So $K\ge2$. With two coordinates on the
lowest level and one on each higher level there are $K+2$ vertices and
$K+2$ edges. A further coordinate on a level below the highest adds at
least two edges, and a further coordinate on the highest level adds
one edge for each coordinate on the level below. So the lowest level
has size two, the levels between have size one, and the seed is
\eqref{eq:DH}.

\emph{Existence.} For the seeds \eqref{eq:DI} and \eqref{eq:DH}, the
set $U$ of the statement satisfies \eqref{eq:y}. It consists of $n-1$
differences, whose support is a spanning tree, and one negative sum,
on the coordinates with values $0,1$ or $\tfrac12,\tfrac12$. So $U$
is a basis, and its reflections generate the coordinate permutations
and the reflection in a sum, hence $D_n$. The stabilizer of $y$ consists of
the permutations preserving each level, because $z$ has at most one
zero coordinate and no two coordinates of opposite sign; it preserves
$U$. So $U$ is a proper star, and the type is convex by
Corollary~\ref{cor:ADEconvex}.

\emph{Congruence.} For $n\ge5$ the diagram of $D_n$ has two
automorphisms, so by Lemma~\ref{lem:chambernormalizer} the normalizer
consists of the signed coordinate permutations. A congruence between
two of the stars therefore preserves the multiset of the $|z_i|$, and
the $(n-2)+(n-3)=2n-5$ seeds give different types. For $n=4$ the seeds
are $(0,1,2,2)$, $(0,1,2,3)$ and
$(\tfrac12,\tfrac12,\tfrac32,\tfrac52)$. The stars of the first and
the third have one pair of orthogonal roots, one disjoint pair with
inner product $\tfrac12$, and inner product $-\tfrac12$ for the other
four pairs. Their Gram matrices agree up to a permutation, so these
stars are congruent by Corollary~\ref{cor:symmetry}. The star of
$(0,1,2,3)$ has only three pairs of nonorthogonal roots and gives the
second type.
\end{proof}

\section{The groups \texorpdfstring{$E_6$, $E_7$ and $E_8$}{E6, E7 and E8}}\label{sec:exceptionalE}

A group is \emph{simply-laced} if all bonds of its diagram have
label~$3$. For an irreducible simply-laced group the proper stars can
be read off the diagram. A \emph{marking} of a diagram is a nonempty
set of its nodes; the nodes of the set are called marked.

\begin{proposition}[Markings]\label{prop:ADEmarkings}
Let $\W$ be an irreducible simply-laced group. The proper stars with
intrinsic group $\W$, up to congruence, correspond to the markings of
the diagram of $\W$, up to diagram automorphisms, with the following
two properties. Each connected component of the unmarked nodes is a
path, exactly one bond joins it to the marked nodes, and this bond
starts at an end of the path. Each marked node is joined to at most
one such path.

Explicitly, let $\delta_1,\ldots,\delta_n$ be the simple roots and let
$y$ have inner product $-1/2$ with the marked simple roots and $0$
with the others. For a marked node $\delta_m$ with attached path
$\delta_1,\ldots,\delta_{m-1}$, numbered from the free end, put
$v_i=\delta_i+\cdots+\delta_m$ for $1\le i\le m$. The star consists of
these vectors for all marked nodes.
\end{proposition}
\begin{proof}
\emph{From stars to markings.} Let $U$ be a proper star. As in the
proof of Corollary~\ref{cor:ADEconvex}, its vectors have pairwise
inner products $0$ or $\pm1/2$. If $\langle u_i,u_j\rangle=1/2$, then
$u_i-u_j=r_{u_j}u_i$ is a unit root with coordinate sum zero, so its
reflection $r$ lies in $H$ and permutes $U$. It exchanges $u_i$ and
$u_j$. For any other $u_k$, the vector $ru_k-u_k$ is a multiple of
$u_i-u_j$, and it is a difference of two vectors of $U$; by
independence it is zero. So $u_k$ is orthogonal to $u_i-u_j$, that is,
$u_i$ and $u_j$ have the same inner products with all other vectors of
$U$. Hence the relation $\langle u_i,u_j\rangle=1/2$ partitions $U$
into classes, any two vectors of a class have inner product $1/2$, and
the inner product of vectors from two different classes depends only
on the classes and is $0$ or $-1/2$.

Order each class as $v_1,\ldots,v_m$ and put $\delta_i=v_i-v_{i+1}$ for
$i<m$ and $\delta_m=v_m$. The vectors $\delta_i$ of all classes form a
basis $\Delta$ of unit roots. Inside a class,
$\langle\delta_i,\delta_{i+1}\rangle=-1/2$ and the other inner products
vanish. For two classes, only the last vectors can be nonorthogonal,
with inner product $-1/2$. So all inner products in $\Delta$ are $0$
or $-1/2$.

We claim that $\Delta$ is the set of simple roots of a chamber. The
reflections $r_i$ preserve the lattice of integral combinations of
$U$, because $2B$ is integral, so by Lemma~\ref{lem:allroots} all unit
roots have integral coordinates in $U$, and hence in $\Delta$. Suppose
that a unit root has coordinates of both signs in $\Delta$, and write
it as $p-q$, where $p$ and $q$ are nonzero nonnegative integral
combinations with disjoint supports. Then $\langle p,q\rangle\le0$,
and $\|p\|^2$ and $\|q\|^2$ are positive integers, so
$\|p-q\|^2\ge2$, a contradiction. So every unit root is a nonnegative
or a nonpositive combination of $\Delta$. Then no mirror meets the
open cone of the points having positive inner product with all of
$\Delta$, and the walls of this cone are mirrors, so its closure is a
chamber with simple roots $\Delta$.

The diagram of $\Delta$ is the diagram of $\W$. By \eqref{eq:y},
$\langle y,\delta_i\rangle$ is $0$ for the differences and $-1/2$ for
the last vector of each class. Mark the latter nodes. The unmarked
nodes of a class form a path $\delta_1,\ldots,\delta_{m-1}$ whose only
bond to other nodes joins $\delta_{m-1}$ to $\delta_m$. So the marking
has the two properties, and $U$ is obtained from it as in the
statement.

\emph{From markings to stars.} Conversely, take a marking with the two
properties and define $y$ and the vectors $v_i$ as in the statement.
The vectors $v_i$ of one marked node are unit roots of the subsystem
of type $A_m$ generated by $\delta_1,\ldots,\delta_m$. All of them
together form a basis $U$, since the $\delta_i$ are recovered as
$v_i-v_{i+1}$ and $v_m$, and they satisfy \eqref{eq:y}. The point $-y$
lies in the chamber of $\Delta$, so $H$ is generated by the
reflections in the unmarked simple roots. The reflection in $\delta_i$
with $i<m$ exchanges $v_i$ and $v_{i+1}$ and fixes all other vectors
of $U$, because $\delta_i$ is orthogonal to them. So
\eqref{eq:proper} holds. The reflections in $U$ generate $\W$: the
reflection in $\delta_i=r_{v_{i+1}}v_i$ is conjugate to the reflection
in $v_i$ by $r_{v_{i+1}}$.

\emph{Congruence.} The two constructions are inverse to each other.
The classes are determined by the Gram matrix of $U$, and reordering a
class changes $\Delta$ by an element of $H$, which gives an isomorphic
marked diagram. A congruence of stars therefore induces an isomorphism
of marked diagrams. Conversely, an isomorphism of marked diagrams
extends to an orthogonal map of the simple roots that carries one star
to the other.
\end{proof}

\begin{corollary}\label{cor:Eanalyticalcounts}
There are $8$, $17$ and $22$ indecomposable simple uniform polytopes
with intrinsic group $E_6$, $E_7$ and $E_8$, respectively. All are
convex.
\end{corollary}
\begin{proof}
The diagram of $E_n$ consists of a node of degree three and three arms
with $L=(2,n-4,1)$ nodes. The node of degree three is marked.
Otherwise its component of unmarked nodes would not be a path, or it
would be joined to the marked nodes by more than one bond, or by a
bond not starting at an end. On each arm the marked nodes are the
$a_i$ nodes nearest to the centre, for some $0\le a_i\le L_i$, since
an unmarked node between two marked nodes would be joined to both. An
arm with $a_i=0$ is a path attached to the central node, so at most
one $a_i$ is zero. These conditions are also sufficient. The number of
admissible markings is therefore
$L_1L_2L_3+L_1L_2+L_1L_3+L_2L_3$, that is, $12$, $17$ and $22$. Only
the diagram of $E_6$ has a nontrivial automorphism, which exchanges
the two arms with two nodes. It fixes the four markings with
$a_1=a_2\in\{1,2\}$ and $a_3\in\{0,1\}$, so there are $(12+4)/2=8$
classes of markings for $E_6$. Convexity follows from
Corollary~\ref{cor:ADEconvex}.
\end{proof}

The same count applied to the diagrams of $A_n$ and $D_n$ recovers the
numbers of Propositions~\ref{prop:A} and~\ref{prop:D}.

\section{Exact enumeration in ranks three and four}\label{sec:computation}
The groups $H_3$, $F_4$ and $H_4$ are treated by an exhaustive search
over all connected stars of ranks three and four with labels in $\D$.
By Theorem~\ref{thm:factor} this covers all indecomposable types of
these ranks. The code and its full output are in Online Resource~1.

\subsection{Exact arithmetic}
Write $\varphi=(1+\sqrt5)/2$. By \eqref{eq:gram}, the off-diagonal
entries of $2B$ are
\[
\begin{array}{c|rrrrrrrrr}
p&3&4&5&5/2&6&8&8/3&10&10/3\\\hline
2B_{ij}&1&0&1-\varphi&\varphi&-1&-\sqrt2&\sqrt2&-\varphi&\varphi-1.
\end{array}
\]
They lie in $\Z[\sqrt2,\varphi]$. An element of this ring is stored
as four integer coefficients of $1,\sqrt2,\varphi,\sqrt2\varphi$, with
$(\sqrt2)^2=2$ and $\varphi^2=\varphi+1$; elimination uses rational
coefficients. To find the sign of an element, write it as
$(a+b\sqrt2)+(c+d\sqrt2)\sqrt5$. If the two summands have opposite
signs, compare their squares in $\Q(\sqrt2)$, where signs are decided
in the same way. No floating-point arithmetic is used.

\subsection{Candidates}
A candidate is a symmetric matrix of labels in $\D$ whose
nonorthogonality graph is connected, up to simultaneous permutation of
rows and columns. In rank three there are $\binom{11}{3}=165$
multisets of three labels, of which nine are disconnected, which
leaves $156$ candidates. In rank four the candidates are obtained from
the proper stars of rank three by the following lemma.

\begin{lemma}\label{lem:hereditaryproper}
Every subset of a proper star is a proper star. A connected graph with
at least two vertices has two vertices each of whose deletion leaves
a connected graph.
\end{lemma}
\begin{proof}
For $J\subseteq[n]$ put $U_J=\{u_j:j\in J\}$ and $E_J=\Span U_J$. The
seed of $U_J$ is the orthogonal projection $y_J$ of $y$ to $E_J$, and
its group $\W_J$ is finite and fixes $E_J^\perp$ pointwise. An element
of $\W_J$ that fixes $y_J$ therefore fixes $y$. It then lies in $H$
and preserves $U\cap E_J=U_J$. For the second statement take two
leaves of a spanning tree.
\end{proof}

So every connected proper star of rank $n$ has two vectors whose
deletions give connected proper stars of rank $n-1$; these share a
subset of $n-2$ vectors. Conversely, for each connected proper star
of rank $n-1$ we record every deletion of one vector together with the
labels between the deleted vector and the others. We glue two such
records along every label-preserving isomorphism of their common part
and try every label in $\D$ for the pair of deleted vectors. We keep
the connected results all of whose vertex deletions split into proper
stars already found.

\subsection{Tests}
Each candidate is tested as follows. First, $B$ must be positive
definite, which is checked by exact elimination. Next we compute the
closure of $U$ under the reflections $r_i$; in coordinates $a$ with
respect to $U$, the reflection $r_i$ replaces $a_i$ by $a_i-(2Ba)_i$.
The star is connected, so $\W$ is irreducible if it is finite. An
irreducible finite reflection group has at most $30$ unit roots in
rank three and $120$ in rank four
(Table~\ref{tab:reflectiongroups}), so a larger closure proves that
$\W$ is infinite. Otherwise the closure is a finite spanning set
preserved by $\W$, so $\W$ is finite, and the closure is its set
$\Phi$ of unit roots by Lemma~\ref{lem:allroots}. We then test \eqref{eq:proper} with the reflections
in the roots of coordinate sum zero, and convexity with
\eqref{eq:convex}. The number of unit roots identifies the intrinsic
group in each of these ranks; in particular $30$, $48$ and $120$
roots mean $H_3$, $F_4$ and $H_4$.

Every candidate that passes is a proper star and gives a polytope by
Theorem~\ref{thm:proper}, and by Lemma~\ref{lem:hereditaryproper} every
connected proper star occurs among the candidates.
Table~\ref{tab:search} records the outcome.

\begin{table}[htbp]
\centering\small
\begin{tabular}{rrrrrrr}
\toprule Rank&Candidates&Not positive&Infinite&Enlarged&Proper&Convex\\\midrule
3 & 156 & 62 & 50 & 24 & 20 & 9\\
4 & 132 & 39 & 20 & 8 & 65 & 19\\
\bottomrule
\end{tabular}
\caption{Exhaustive search over connected stars of ranks three and
four. A candidate is rejected if its Gram matrix is not positive
definite, if its group is infinite, or if the stabilizer of the seed
does not preserve the star (``enlarged'').}
\label{tab:search}
\end{table}

Online Resource~1 also contains two checks. The same search continued
through rank eight recovers the counts for the classical groups and
for $E_6$, $E_7$, $E_8$ in these ranks. Independently, enumerating the
convex Wythoff orbits from marked diagrams
\cite[Secs.~8.2--8.3]{Johnson}\cite{Maxwell} gives the same $176$
convex stars in ranks three through eight. The two searches use
different candidate sets; they share the exact arithmetic and the
comparison of Gram matrices.

\section{Coordinates and face numbers}\label{sec:chambercoordinates}

Let $y$ be the seed of a proper star, at unit edge length. In
coordinates adapted to the intrinsic group we move $y$ into a fixed
chamber by an element of $\W$ and normalize it to the unit sphere.
The resulting point $x$ gives the vertex set $\W x$, of edge length
$1/\|y\|$. Moving the star by the same element of $\W$ gives the faces
by \eqref{eq:faces}. The star is needed for nonconvex types: different
types can share the point $x$. For the classical groups we use the
chambers
\[
\begin{aligned}
 C_A&=\{x\in\R^{n+1}:\textstyle\sum_i x_i=0,\ x_1\le\cdots\le x_{n+1}\},\\
 C_B&=\{x\in\R^n:0\le x_1\le\cdots\le x_n\},\\
 C_D&=\{x\in\R^n:|x_1|\le x_2\le\cdots\le x_n\}.
\end{aligned}
\]
The segment has the vertices $\pm1$. The polygon $\{a/b\}$ has the
vertices $(\cos(2\pi j/a),\sin(2\pi j/a))$ with $0\le j<a$ and edge
length $2\sin(\pi b/a)$. Its intrinsic group is $I_2(m)$ with
$m=a/\gcd(a,2)$. If $a=m$, the vertices lie on mirrors. If $a=2m$,
they lie midway between adjacent mirrors.

\subsection{Classical coordinates}
We use $z=\sqrt2\,y$ and the levels of Section~\ref{sec:classical}, so
the edge length on the unit sphere is $\sqrt2/\|z\|$. The number of
vertices is the order of the group divided by the order of the
stabilizer of the seed.

For $A_n$, let $m_0,\ldots,m_{k-1}$ be the level sizes of
Proposition~\ref{prop:A}, and put $N=n+1$ and $T=\sum_jjm_j$. The
coordinates of $z$ on level $j$ equal $j-T/N$, so that their sum is
zero, and
\begin{equation}\label{eq:Achamber}
 x=\frac{z}{\|z\|},\qquad \|z\|^2=\sum_j j^2m_j-T^2/N,\qquad
 f_0=\frac{N!}{\prod_j m_j!}.
\end{equation}

For $B_n$, let $m_0,\ldots,m_{k-1}$ be the level sizes of
Proposition~\ref{prop:B} and let $r$ be the index of the marked level.
The coordinates of $z$ on level $j$ equal $j-r-1/\sqrt2$. Write
$\operatorname{sort}(|z|)$ for the vector of their absolute values in
increasing order. Then
\begin{equation}\label{eq:Bchamber}
 x=\frac{\operatorname{sort}(|z|)}{\|z\|},\qquad
 \|z\|^2=\sum_j m_j(j-r-1/\sqrt2)^2,\qquad
 f_0=\frac{2^n n!}{\prod_j m_j!}.
\end{equation}
The absolute values on different levels are different and nonzero,
because $\sqrt2$ is irrational.

For $D_n$, the seeds \eqref{eq:DI} and \eqref{eq:DH} lie in $C_D$,
and $x=z/\|z\|$. Their stabilizers have orders $a!$ and $2\,a!$, so
\begin{equation}\label{eq:Dchamber}
 f_0=2^{n-1}n!/a!\quad\text{for \eqref{eq:DI}},\qquad
 f_0=2^{n-2}n!/a!\quad\text{for \eqref{eq:DH}}.
\end{equation}
With $k$ levels, the point $x$ lies in the relative interior of a face
of dimension $k-2$ of the spherical chamber for $A_n$ and of dimension
$k-1$ for $B_n$; for both families of $D_n$ the dimension is $K$.

\subsection{Classical face numbers}
To evaluate \eqref{eq:fv} we need $v_J=|\W_Jy|$ for the subsets of the
star. Take the support graph of the two-coordinate roots in the
subset, and call a coordinate marked if its short root belongs to the
subset. The
group $\W_J$ acts separately on the coordinates of each connected
component, so $v_J$ is the product of the orbit sizes of the
components. For a component with $r$ coordinates, the orbit size is
\[
 \frac{r!}{\prod_t m(t)!}\cdot
 \begin{cases}
  1 & \text{for a tree without marked coordinate},\\
  2^r & \text{for a tree with a marked coordinate},\\
  2^{r-1} & \text{for a component containing the cycle}.
 \end{cases}
\]
In the first case, change signs so that the roots of the tree become
differences; the group then acts by all permutations of the $r$
coordinates, and $m(t)$ is the number of coordinates of the component
with value $t$ after the sign changes. In the second case the group
acts by all signed permutations, and in the third by the signed
permutations with an even number of sign changes. In these two cases
$m(t)$ is the number of coordinates with absolute value $t$, and the
stabilizer has order $\prod_tm(t)!$ because the component has no zero
coordinate in type $B_n$ and at most one in type $D_n$.

\subsection[Types H3, F4, H4]{Types $H_3,F_4,H_4$}\label{subsec:exceptionalhfh}

Put $\psi=\varphi-1=1/\varphi$. We use the unit roots
\begin{align*}
 \Phi_{H_3}={}&\{\pm e_i:1\le i\le3\}\ \cup
 \tfrac12\{\text{even permutations of }(\pm1,\pm\psi,\pm\varphi)\},\\
 \Phi_{F_4}={}&\{\pm e_i:1\le i\le4\}
 \ \cup\ \tfrac12\{(\pm1,\pm1,\pm1,\pm1)\}\\
 &{}\cup\{(\pm e_i\pm e_j)/\sqrt2:1\le i<j\le4\},\\
 \Phi_{H_4}={}&\{\pm e_i:1\le i\le4\}
 \ \cup\ \tfrac12\{(\pm1,\pm1,\pm1,\pm1)\}\\
 &{}\cup\ \tfrac12\{\text{odd permutations of }
                    (0,\pm1,\pm\varphi,\pm\psi)\},
\end{align*}
with all signs independent. The simple roots, in the order of the
diagrams $[5,3]$, $[3,4,3]$ and $[5,3,3]$, are
\begin{align*}
 H_3:\quad& e_1,\quad\tfrac12(-\varphi,-1,\psi),\quad e_2;\\
 F_4:\quad&\tfrac1{\sqrt2}(0,-1,1,0),\quad
       \tfrac1{\sqrt2}(-1,1,0,0),\quad e_1,\quad
       \tfrac12(-1,-1,-1,1);\\
 H_4:\quad& e_2,\quad\tfrac12(-1,-\varphi,\psi,0),\quad
       e_1,\quad\tfrac12(-1,0,-\varphi,\psi).
\end{align*}
Their reflections generate groups of orders $120$, $1152$ and
$14400$, with chambers
\begin{align*}
 C_{H_3}={}&\{x:x_1\ge0,\ x_2\ge0,
                  \ x_3\ge\varphi^2x_1+\varphi x_2\},\\
 C_{F_4}={}&\{x:0\le x_1\le x_2\le x_3,
                  \ x_1+x_2+x_3\le x_4\},\\
 C_{H_4}={}&\{x:x_1\ge0,\ x_2\ge0,
                  \ x_3\ge\varphi x_1+\varphi^2x_2,
                  \ x_4\ge\varphi x_1+\varphi^2x_3\}.
\end{align*}
The catalogue in Online Resource~1 lists, for each of the $12$, $11$
and $37$ types, the seed $y$ in its chamber, $\|y\|^2$, the star $U$
and all face numbers. The roots of $U$ are given by their zero-based
positions in the list of unit roots, ordered lexicographically by
their coefficients with respect to $1,\sqrt2,\varphi,\sqrt2\varphi$,
coordinate after coordinate.

For example, the types H4-33 and H4-35 of the catalogue have the same
point
\[
 x=(0,\,2-\varphi,\,1,\,3\varphi-1)/4,
\]
the same edge length $1/2$ and the same face numbers
$(f_0,f_1,f_2,f_3)=(2400,4800,2160,240)$. Their stars have two-face
labels $5/2,10$ and $5,10/3$, respectively, so they are not congruent.

\subsection{The seeds of ranks three and four}\label{sec:charts}
\begin{figure}[tbp]
\centering
\includegraphics{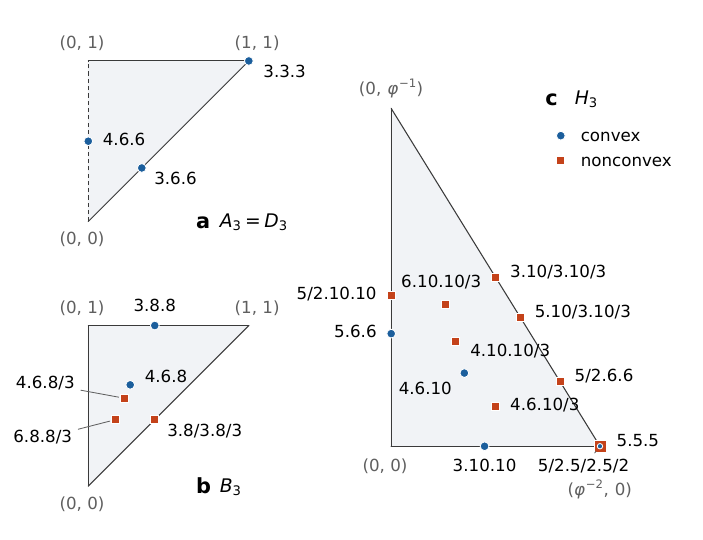}
\caption{Seeds of the indecomposable types of rank three in the chart
$(x_1/x_3,x_2/x_3)$: (a) $A_3=D_3$ in $C_D$ folded along $x_1=0$
(dashed); (b) $B_3$ in $C_B$; (c) $H_3$ in $C_{H_3}$. Circles are
convex types and squares nonconvex ones. Each seed is labelled by the
two-face labels of its star, and the corners of the chambers by their
chart coordinates}
\label{fig:rank3}
\end{figure}

\begin{figure}[p]
\centering
\includegraphics{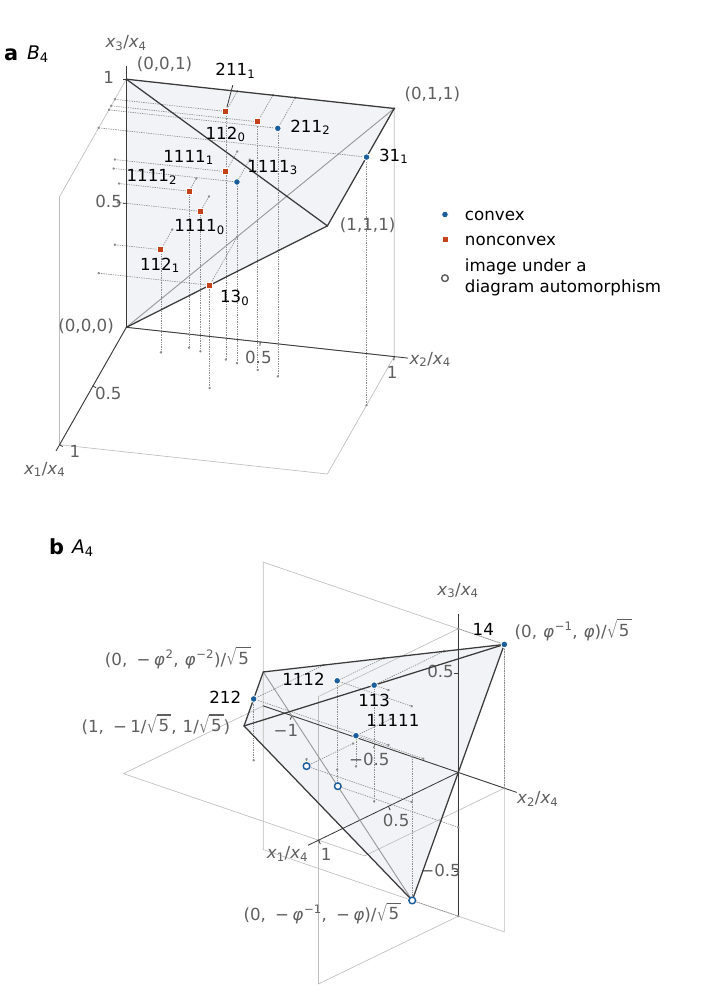}
\caption{Seeds of the types of rank four with groups $B_4$ and $A_4$
in the chart $(x_1/x_4,x_2/x_4,x_3/x_4)$, in orthogonal projection.
Dashed lines join each seed to its projections on the three coordinate
planes. (a) $B_4$ in $C_B$, labelled by the level sizes, with the
index $r$ of the marked level as subscript. (b) $A_4$ in the chamber
\eqref{eq:A4chamber}, labelled by the level sizes}
\label{fig:BA4}
\end{figure}

\begin{figure}[tbp]
\centering
\includegraphics{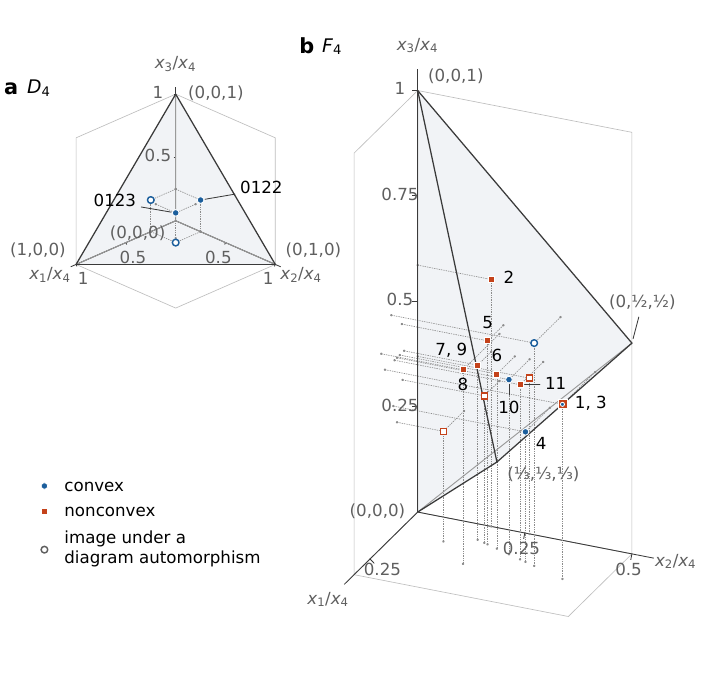}
\caption{Seeds of the types with groups $D_4$ and $F_4$, drawn as in
Fig.~\ref{fig:BA4}. (a) $D_4$ in the chamber \eqref{eq:D4chamber},
labelled by the seeds $z$ of \eqref{eq:DI}. (b) $F_4$ in $C_{F_4}$,
labelled by the numbers of the catalogue in Online Resource~1; two
numbers at one marker are types with the same point}
\label{fig:DF4}
\end{figure}

\begin{figure}[p]
\centering
\includegraphics{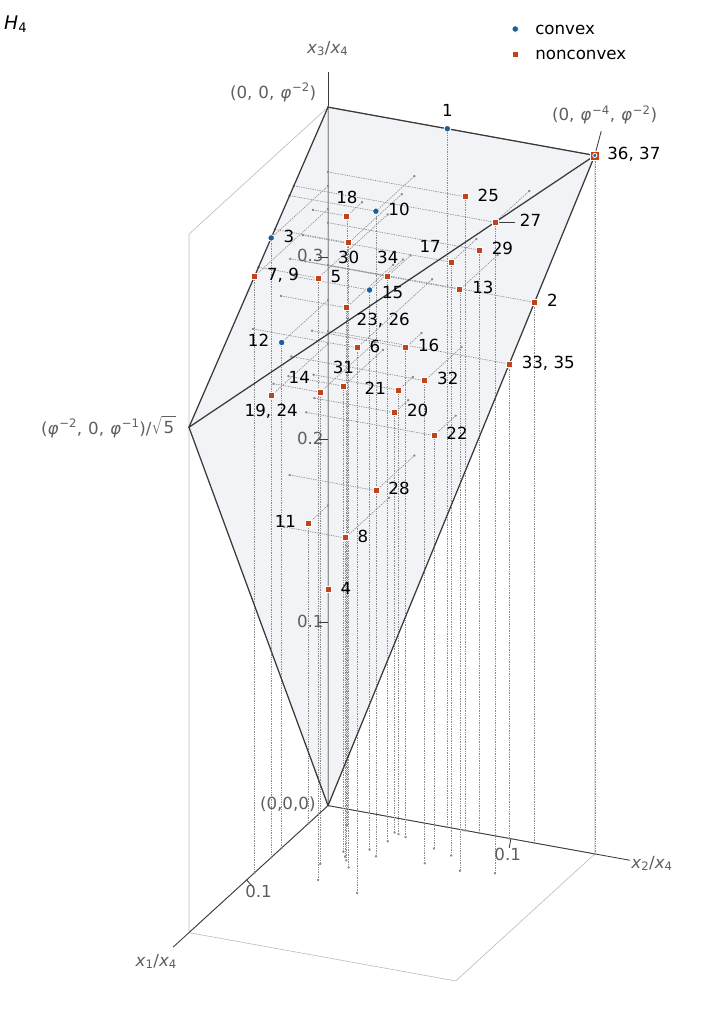}
\caption{Seeds of the types with group $H_4$ in $C_{H_4}$, drawn as
in Fig.~\ref{fig:BA4} and labelled by the numbers of the catalogue in
Online Resource~1}
\label{fig:H4}
\end{figure}

Figures~\ref{fig:rank3}--\ref{fig:H4} show the seeds of all
indecomposable types of ranks three and four. A chamber is drawn in
the affine chart in which the last coordinate equals one, so a seed
$y$ appears at the point $(y_1/y_n,\ldots,y_{n-1}/y_n)$. For $B_n$,
$H_3$, $F_4$ and $H_4$ the chambers are $C_B$, $C_{H_3}$, $C_{F_4}$
and $C_{H_4}$. The groups $A_3$, $A_4$ and $D_4$ are drawn as
subgroups of $B_3$, $H_4$ and $F_4$, in the coordinates of the larger
group.

The group $A_3$ is $D_3$, with roots $(\pm e_i\pm e_j)/\sqrt2$ in
$\R^3$. Its chamber $C_D$ is folded onto $C_B$ by
$x_1\mapsto|x_1|$, which identifies the seeds exchanged by the diagram
automorphism. The level sizes $(1,3)$, $(1,1,2)$ and $(1,1,1,1)$ of
Proposition~\ref{prop:A} correspond to
$z=(\tfrac12,\tfrac12,\tfrac12)$, $(\tfrac12,\tfrac12,\tfrac32)$ and
$(0,1,2)$.

The roots
\[
 \tfrac12(-1,1,1,1),\qquad e_1,\qquad
 \tfrac12(-1,-\varphi,\psi,0),\qquad\tfrac12(0,\psi,-\varphi,1)
\]
of $H_4$ have, in this order, the diagram of $A_4$. Their reflections
generate a subgroup $A_4$ of $H_4$ with chamber
\begin{equation}\label{eq:A4chamber}
 \{x:x_1\ge0,\ \ x_1-x_2-x_3\le x_4,\ \ x_1+\varphi x_2\le\psi x_3,
 \ \ \varphi x_3-\psi x_2\le x_4\}.
\end{equation}
A seed $z$ of Proposition~\ref{prop:A} with $z_1\le\cdots\le z_5$ is
placed at the point of this chamber whose inner products with the
four roots are $(z_{i+1}-z_i)/2$ for $i=1,\ldots,4$. Taking the roots
in the opposite order gives the image of this point under the diagram
automorphism, which is a second point for the same type unless the
level sizes are symmetric.

The reflections in the roots $e_1$, $e_2$, $e_3$ and
$\tfrac12(-1,-1,-1,1)$ of $F_4$ generate a subgroup $D_4$ with chamber
\begin{equation}\label{eq:D4chamber}
 \{x:x_1\ge0,\ x_2\ge0,\ x_3\ge0,\ \ x_1+x_2+x_3\le x_4\},
\end{equation}
the union of the six images of $C_{F_4}$ under the permutations of
$x_1,x_2,x_3$. These permutations induce the six automorphisms of the
diagram of $D_4$. They fix the point of the seed $(0,1,2,3)$ of
\eqref{eq:DI}. The seed $(0,1,2,2)$ has three images, which are the
points of the seeds $(0,1,2,2)$ and
$(\pm\tfrac12,\tfrac12,\tfrac32,\tfrac52)$ in $C_D$; this is the
coincidence of Proposition~\ref{prop:D} for $n=4$. The reversal of
the diagram of $F_4$ is also induced by an isometry that preserves
$\Phi_{F_4}$ and $C_{F_4}$, so a seed of $F_4$ and its image under
this isometry represent the same type.

The charts of rank four are three-dimensional and are drawn in
orthogonal projection. Dashed lines join each seed to its orthogonal
projections on the planes $x_1=0$, $x_2=0$ and $x_3=0$ of the chart,
which are outlined in grey. A seed lies on a wall of its chamber
exactly when its stabilizer is nontrivial. Several types can occupy
the same point, as in the example above; their vertex sets then agree
up to scaling. This happens for one pair of types of $H_3$, the
dodecahedron and the great stellated dodecahedron $\{5/2,3\}$, for two
pairs of $F_4$ and for five pairs of $H_4$.

\subsection[Types E6, E7, E8]{Types $E_6,E_7,E_8$}
\label{sec:Ecoordinates}

We realize the three groups in $\R^8$. For $n\in\{6,7,8\}$ put
\begin{align}
 \nu_1&=\tfrac12(e_1-e_2-e_3-e_4-e_5-e_6-e_7+e_8),\notag\\
 \nu_j&=e_j-e_{j-1}\qquad(2\le j\le n-1),\notag\\
 \nu_n&=e_1+e_2.                                      \label{eq:E-simple-roots}
\end{align}
These vectors have squared length $2$. Their diagram is the path
$\nu_1,\ldots,\nu_{n-1}$ with $\nu_n$ joined to $\nu_3$, and all bonds
have label $3$. They span the subspaces
\[
 V_6=\{x:x_6=x_7=-x_8\},\qquad
 V_7=\{x:x_7=-x_8\},\qquad V_8=\R^8.
\]
The group $E_n$ is generated by the reflections
\begin{equation}
 s_i(x)=x-\langle x,\nu_i\rangle\nu_i
 \qquad(1\le i\le n)                                \label{eq:E-reflections}
\end{equation}
of $V_n$, and
$\{x\in V_n:\langle x,\nu_i\rangle\ge0\text{ for all }i\}$ is a chamber.

Let $C=(\langle\nu_i,\nu_j\rangle)_{i,j}$ be the matrix with diagonal
entries $2$, entries $-1$ at the bonds, and zeros elsewhere. Let
$A\subseteq\{1,\ldots,n\}$ be a marking as in
Proposition~\ref{prop:ADEmarkings}, with indicator vector
$\mathbf1_A$, and define
\begin{equation}
 c=C^{-1}\mathbf1_A,\qquad
 z=\sum_{i=1}^n c_i\nu_i,\qquad
 S=\langle z,z\rangle=\mathbf1_A^{\mathsf T}C^{-1}\mathbf1_A.
                                                               \label{eq:E-seed}
\end{equation}
Then $c$ and $z$ are rational, and $\langle z,\nu_i\rangle$ is $1$
for $i\in A$ and $0$ otherwise. The unit-edge seed is $y=z/\sqrt2$,
and on the unit sphere the vertex set and the edge length are
\begin{equation}
 \{wz/\sqrt S:w\in E_n\},\qquad
 \sqrt{2/S}.                                  \label{eq:E-vertices}
\end{equation}
The stabilizer of $y$ is the group $H$ generated by the $s_i$ with
$i\notin A$, and the star consists of the vectors $-w\nu_i/\sqrt2$
with $i\in A$ and $w\in H$. The number of vertices is $|E_n|/|H|$,
where $|H|$ is the product of the orders of the groups of the
components of the unmarked nodes, and the other face numbers follow
from \eqref{eq:fv}. The catalogue in Online Resource~1 lists the
coordinates and face numbers of all $47$ types. Its verification
program checks the seeds and stars of all $107$ types of the groups
$H_3$, $F_4$, $H_4$, $E_6$, $E_7$, $E_8$ against the results of the
search of Section~\ref{sec:computation} and recomputes their face
numbers by \eqref{eq:fv}.

\section{Enumeration of products}\label{sec:products}
By Theorem~\ref{thm:factor}, a simple uniform polytope is determined
by the multiset of its indecomposable factors, and every multiset
occurs. If $\mu_r$ types of indecomposable factors of rank $r$ are
allowed, the number $b_n$ of products of rank $n$ has the generating
function
\[
 F(t)=\sum_{n\ge0}b_nt^n=\prod_{r\ge1}(1-t^r)^{-\mu_r}.
\]
A product is convex exactly when all its factors are, and its
two-faces are those of its factors together with squares, which are
the products of two edges of different factors. The labels in $\C$
and in $\D$ allow five and eight regular polygons other than the
square, so Table~\ref{tab:reflectiongroups} gives the exponents in
Theorem~\ref{thm:main}(5). The sequences begin, from $n=0$,
\[
\begin{aligned}
 \widetilde\alpha &: 1,1,6,15,49,110,315,746,1867,\\
 \widetilde\beta &: 0,0,3,14,81,210,910,2825,9359,\\
 \widetilde\gamma &: 1,1,9,29,130,320,1225,3571,11226 .
\end{aligned}
\]
Logarithmic differentiation of $F$ gives the recursion
$n b_n=\sum_{k=1}^n b_{n-k}\sum_{d\mid k}d\mu_d$ with $b_0=1$. The
same formulas hold for any finite set of labels containing $4$, with
$\mu_r$ the number of indecomposable factors of rank $r$ whose labels
lie in this set.

\backmatter
\bmhead{Supplementary information}
\textbf{Online Resource 1} (\texttt{ESM\_1.zip}) contains the code for
the exact enumeration and its verification, the catalogue of connected
stars of ranks three through eight, the chamber coordinates and face
numbers of the exceptional types, the counting sequences, and the
script that draws Figures~\ref{fig:rank3}--\ref{fig:H4}.

\section*{Statements and Declarations}
\bmhead{Funding}
The author's postdoctoral position at the University of Copenhagen is
funded by the Carlsberg Foundation through the Semper Ardens:
Accelerate grant CF23-1096, awarded in 2023 to Martin Bladt.

\bmhead{Competing interests}
The author has no competing interests to declare.

\bmhead{Data and code availability}
All data and code, with instructions to reproduce the results, are
provided in Online Resource~1. The same archive is deposited at Zenodo
\cite{AveniZenodo}, \url{https://doi.org/10.5281/zenodo.25107225},
under the Creative Commons Attribution 4.0 International licence.

\bmhead{Use of generative artificial intelligence}
OpenAI Codex assisted with language editing, proof review, software
development, computational checks and literature searches. Claude
(Anthropic) assisted with revising the exposition, with an independent
check of the proofs and computations, and with the script in Online
Resource~1 that computes Figures~\ref{fig:rank3}--\ref{fig:H4} from
the data. The author verified all text, proofs and code and takes full
responsibility for the content of this article.

\setlength{\bibsep}{0.6em}
\bibliography{references}
\end{document}